\documentclass[11pt]{amsart}
\usepackage[letterpaper,margin=1.15in]{geometry}
\usepackage{amsmath,amssymb,amsthm,mathtools}
\usepackage{enumitem}
\usepackage{booktabs}
\usepackage[colorlinks=true,linkcolor=blue,citecolor=blue,urlcolor=blue]{hyperref}

\newtheorem{theorem}{Theorem}[section]
\newtheorem{corollary}[theorem]{Corollary}
\newtheorem{lemma}[theorem]{Lemma}
\newtheorem{proposition}[theorem]{Proposition}
\theoremstyle{definition}
\newtheorem{question}[theorem]{Question}

\newtheorem*{definition*}{Definition}
\theoremstyle{remark}
\newtheorem{remark}[theorem]{Remark}
\numberwithin{equation}{section}

\newcommand{\F}{\mathbb{F}}
\newcommand{\Z}{\mathbb{Z}}
\newcommand{\Q}{\mathbb{Q}}
\newcommand{\R}{\mathbb{R}}
\newcommand{\C}{\mathbb{C}}

\newcommand{\E}{\mathbb{E}}
\newcommand{\eps}{\varepsilon}
\newcommand{\ol}[1]{\overline{#1}}
\newcommand{\Lone}{L_{1}}
\newcommand{\Ltwo}{L_{2}}
\DeclareMathOperator{\re}{Re}

\begin{document}

\title[Common systems of two linear equations]{Common systems of two linear equations in five variables}
\author{Vihaan Vajpeyi}


\begin{abstract}
A system of linear equations $L$ in $k$ variables is common over $\F_p$ if every two-colouring of
$\F_p^n$ has at least as many monochromatic solutions of $L$, asymptotically, as a random
colouring. Dong, Li and Zhao determined which irredundant systems of two equations in five
variables are common, with two exceptions, and asked about those. We prove that both
exceptional systems,
\[
\begin{pmatrix}1&1&-1&-1&0\\ 1&-1&3&0&-3\end{pmatrix}
\qquad\text{and}\qquad
\begin{pmatrix}1&1&-1&-1&0\\ 2&-2&3&0&-3\end{pmatrix},
\]
are common over $\F_p$ for every prime $p$. This completes the classification of the
irredundant $2\times5$ systems that are common over $\F_p$ for all sufficiently large primes
$p$.

The proof writes the deviation from the random count as a quartic form in the Fourier
coefficients, discards one square, and is left with a quadratic form in the squared moduli
$x_r=|\widehat h(r)|^2$. That form is not positive semidefinite. It is nonnegative for
$x\ge0$ because it splits, along zigzag chains of frequencies, into copies of the
one-dimensional form $\sum_n\bigl(\tfrac14z_n^2-\tfrac12z_nz_{n+1}+\tfrac12z_nz_{n+2}\bigr)$,
which we show is nonnegative on nonnegative sequences by induction. Within the family of
systems with rows $(1,1,-1,-1,0)$ and $(u,-u,v,0,-v)$, $v>u>0$, this splitting exists only
for the two exceptional systems.

For the first system we also prove, with a computer-assisted local inequality verified in
exact arithmetic, the stability estimate
$t_L(f)+t_L(1-f)\ge 2^{-4}+\tfrac1{40}\|f-\E f\|_{U^2}^4$ for $p\ge5$. The second system
admits no such estimate, and for a set of primes of positive density, beginning with
$61$ and $67$, it has non-constant colourings with exactly the random number of
monochromatic solutions.
\end{abstract}

\maketitle

\section{Introduction}

Let $L\in\Z^{m\times k}$ be an integer matrix, regarded as the system of $m$ linear equations
$L\mathbf x=0$ in $k$ variables. For a prime $p$, $n\ge1$ and $f\colon\F_p^n\to\R$ put
\[
t_L(f)=\E_{\mathbf x\in(\F_p^n)^k,\ L\mathbf x=0}\ f(x_1)f(x_2)\cdots f(x_k),
\]
the average over all solutions of $L\mathbf x=0$ in $\F_p^n$. If $f$ is the indicator
function of a set $A$, then $t_L(f)+t_L(1-f)$ is the proportion of solutions that are
monochromatic in the colouring $(A,A^c)$, and for a random set $A$ it is $2^{1-k}+o(1)$.
Following Saad and Wolf~\cite{SW}, the system $L$ is \emph{common over $\F_p$} if
\[
t_L(f)+t_L(1-f)\ \ge\ 2^{1-k}\qquad\text{for all $n\ge1$ and all $f\colon\F_p^n\to[0,1]$,}
\]
and \emph{uncommon over $\F_p$} otherwise. This is equivalent to the statement about
two-colourings of $\F_p^n$ as $n\to\infty$; see \cite{FPZ}. The system is
\emph{Sidorenko over $\F_p$} if $t_L(f)\ge(\E f)^k$ for all such $f$, which implies
commonness by convexity. These notions are the arithmetic counterparts of common and
Sidorenko graphs, going back to Goodman~\cite{Goodman}, Burr and Rosta~\cite{BR},
Thomason~\cite{Thomason} and Sidorenko~\cite{Sid}.

For a single equation the picture is complete. Cameron, Cilleruelo and Serra~\cite{CCS}
showed that an equation with an odd number of variables is common. Fox, Pham and
Zhao~\cite{FPZ} proved that an equation $c_1x_1+\dots+c_kx_k=0$ is Sidorenko exactly when
$k$ is even and the coefficients can be split into pairs $\{c,-c\}$, and that for even $k$ it
is common only in this case. For systems of two or more equations much less is known.
Kam\v{c}ev, Liebenau and Morrison~\cite{KLM1} and Versteegen~\cite{Ver} proved that every
system containing a four-term arithmetic progression is uncommon, answering a question of
Saad and Wolf, and further results on the Sidorenko property are in \cite{KLM2,Alt1,Alt2}. For two
equations in an even number $k$ of variables, Dong, Li and Zhao~\cite{DLZ} and Altman and
Liebenau~\cite{AL} showed that the system is uncommon whenever every nonzero equation in its
row span has at least $k-1$ variables. Over $\F_2$, Kr\'al', Lamaison and Pach~\cite{KLP}
classified, up to finitely many cases, the common systems of two equations in an odd number
of variables, and found common systems that are not translation
invariant.

For two equations in an odd number of variables both behaviours occur. Dong, Li and
Zhao~\cite{DLZ} studied $2\times5$ systems. Call $L\in\Z^{2\times k}$ \emph{irredundant} if
its rows are independent, no column is zero and no vector of the row span has the form
$e_i-e_j$. Two systems are \emph{isomorphic} if one is obtained from the other by permuting
columns and changing the basis of the row span. Write $s(L)$ for the \emph{girth} of $L$, the
least number of nonzero entries of a nonzero vector of the row span. Theorem~1.10 of
\cite{DLZ} lists, up to isomorphism, a set of irredundant $2\times5$ systems that are common
over $\F_p$ for all $p$, and shows that every other irredundant $2\times5$ system is uncommon
over $\F_p$ for all large $p$, with two exceptions:
\[
\Lone=\begin{pmatrix}1&1&-1&-1&0\\ 1&-1&3&0&-3\end{pmatrix},
\qquad
\Ltwo=\begin{pmatrix}1&1&-1&-1&0\\ 2&-2&3&0&-3\end{pmatrix}.
\]
Question~1.11 of \cite{DLZ} asks whether these two systems are common or uncommon. The
authors report that they could not construct a Fourier template witnessing uncommonness,
and that they could not prove commonness either. We show that both are common; in
particular no such template exists.

\subsection{The two systems}

\begin{theorem}\label{thm:main}
The systems $\Lone$ and $\Ltwo$ are common over $\F_p$ for every prime $p$.
\end{theorem}

\begin{corollary}\label{cor:class}
Up to isomorphism, the irredundant $2\times5$ systems that are common over $\F_p$ for all
sufficiently large primes $p$ are the systems listed in \cite[Theorem~1.10(1)]{DLZ} together
with $\Lone$ and $\Ltwo$.
\end{corollary}

For primes $p\ge5$, respectively $p\ge7$, the proof of Theorem~\ref{thm:main} is short and is
the same for the two systems. For the remaining primes the systems degenerate and are handled
directly in Section~\ref{sec:small}.

Both systems have girth $4$, and each set of four variables carries exactly one equation of
the system. For a function $h$ of mean zero, the deviation of $t_L(\tfrac12+h)+t_L(\tfrac12-h)$
from $2^{-4}$ is the sum $\Phi_L(h)$ of the five corresponding solution densities
(Lemma~\ref{lem:reduction}). Two of the five equations have coefficients in cancelling pairs
and contribute nonnegative terms. The other three are not Sidorenko, and each of them alone
can be made negative. So more than half of the critical equations of $\Lone$ and $\Ltwo$ are
uncommon, and commonness comes from an interaction between the five terms. Question~6.2 of
\cite{KLM1} asks: if more than half of the critical systems $L_B$ of $L$ are uncommon, must $L$
be uncommon? Since $s(\Lone)=s(\Ltwo)=4$ is even, the critical systems in the sense of
\cite[Section~2.2]{KLM1} are the equations of length $4$ induced by the system, that is,
these five equations, and the three that are not Sidorenko are uncommon by \cite{FPZ}. So
$\Lone$ and $\Ltwo$ show that the answer is negative. This already follows from
\cite[Theorem~1.10]{DLZ}: the common system with rows $(1,1,-1,-1,0)$ and $(2,-2,1,0,-1)$ on
their list has the same feature, since up to scaling its equations are $(1,1,-1,-1)$, $(2,-2,1,-1)$, $(3,-1,-1,-1)$, $(4,-1,-2,-1)$ and
$(4,-3,-2,1)$, and only the first two are Sidorenko.

\subsection{Stability}

Write $\|h\|_{U^2}^4=\sum_{r}|\widehat h(r)|^4$ for the Gowers $U^2$ norm.
For $\Lone$ the inequality of Theorem~\ref{thm:main} holds with room to spare.

\begin{theorem}\label{thm:gap}
Let $p\ge5$ be prime. For all $n\ge1$ and all $f\colon\F_p^n\to[0,1]$,
\[
t_{\Lone}(f)+t_{\Lone}(1-f)\ \ge\ \frac1{16}+\frac1{40}\,\|f-\E f\|_{U^2}^4 .
\]
\end{theorem}

So a colouring with nearly the random number of monochromatic solutions of $\Lone$ is
quasirandom in the $U^2$ sense. The proof of Theorem~\ref{thm:gap} uses a polynomial
inequality in five nonnegative variables (Lemma~\ref{lem:local}) which we verified by
computer in exact integer arithmetic. This is the only computer-assisted step in the paper,
and Theorem~\ref{thm:main} does not depend on it.
Numerically the best constant is about $0.157$ (Section~\ref{sec:comp}). For $\Ltwo$ there is
no such inequality.

\begin{proposition}\label{prop:nogap}
For every $\eps>0$ and every sufficiently large prime $p$ there is a non-constant
$f\colon\F_p\to[0,1]$ with $\E f=\tfrac12$ and
\[
t_{\Ltwo}(f)+t_{\Ltwo}(1-f)\ \le\ \frac1{16}+\eps\,\|f-\tfrac12\|_{U^2}^4 .
\]
\end{proposition}

For some primes the inequality of Theorem~\ref{thm:main} is attained by non-constant
functions.

\begin{proposition}\label{prop:equal}
Let $p\ge7$ be a prime, and suppose that $\F_p^\times$ has a subgroup $H$ with
$-1,3\in H$, $5\in H\setminus H^2$ and $2\notin H$, where $H^2=\{h^2:h\in H\}$. Then there is
a non-constant $f\colon\F_p\to[0,1]$ with $t_{\Ltwo}(f)+t_{\Ltwo}(1-f)=\tfrac1{16}$. Such a
subgroup exists for $p=61,67,229,349,367$, and for a set of primes of positive density.
\end{proposition}

For the primes $7\le p\le139$ other than $61$ and $67$, numerical minimisation finds no such
$f$ (Section~\ref{sec:comp}); we do not know whether the condition of
Proposition~\ref{prop:equal} is also necessary.

\subsection*{Method}
Let $a_r=\widehat h(r)$ and $x_r=|a_r|^2$. For $\Lone$,
\[
\Phi_{\Lone}(h)=\sum_{r\ne0}\Bigl[x_r^2+x_rx_{3r}
+\re\bigl(a_{2r}^2\ol{a_r}\,\ol{a_{3r}}+a_r\ol{a_{2r}}\,\ol{a_{3r}}a_{4r}+a_{2r}a_{4r}\ol{a_{3r}}^{\,2}\bigr)\Bigr].
\]
The three products in the real part are the three cross terms of
$|u_1+u_2+u_3|^2$ for $u_1=a_r\ol{a_{2r}}$, $u_2=a_{2r}\ol{a_{3r}}$, $u_3=a_{3r}\ol{a_{4r}}$.
Dropping this square leaves the quadratic form
\[
\sum_{r\ne0}\Bigl[x_r^2+x_rx_{3r}-\tfrac12\bigl(x_rx_{2r}+x_{2r}x_{3r}+x_{3r}x_{4r}\bigr)\Bigr]
\]
in the nonnegative variables $x_r$. As a form in real variables it is indefinite, so its
nonnegativity has to use $x\ge0$. We show that it equals $\tfrac14\sum_r(x_{3r}-x_{4r})^2$ plus a form
\[
Q_{\alpha,\beta}(x)=\sum_{s}\Bigl[\tfrac12x_s^2-\tfrac12x_sx_{\alpha s}-\tfrac12x_sx_{\beta s}+x_{\alpha s}x_{\beta s}\Bigr]
\]
with $\alpha s=s/2$ and $\beta s=3s/2$, and that $Q_{\alpha,\beta}(x)\ge0$ for every
nonnegative $x$ and every pair of commuting bijections $\alpha,\beta$
(Lemma~\ref{lem:twoshift}). The reason is that $Q_{\alpha,\beta}$ is a sum, over chains
$\dots,\alpha s,s,\beta s,\beta\alpha^{-1}s,\dots$, of the one-dimensional form
\[
K(z)=\sum_n\Bigl(\tfrac14z_n^2-\tfrac12z_nz_{n+1}+\tfrac12z_nz_{n+2}\Bigr),
\]
and $K(z)\ge0$ for nonnegative sequences by an induction with the explicit value function
$\tfrac14\max(z_N-z_{N-1},0)^2$ (Lemma~\ref{lem:chain}). The same three steps prove the
result for $\Ltwo$, with $\alpha s=2s$, $\beta s=3s$ and the square
$\tfrac14\sum_r(x_{3r}-x_{5r})^2$.

For Theorem~\ref{thm:gap} the square $|u_1+u_2+u_3|^2$ is kept and bounded below by the
triangle inequality.

\subsection*{Notation}
$e_p(t)=e^{2\pi it/p}$. For $f\colon\F_p^n\to\C$ and $r\in\F_p^n$,
$\widehat f(r)=\E_x f(x)e_p(-r\cdot x)$, so that $\widehat f(0)=\E f$ and
$\sum_r|\widehat f(r)|^2=\E|f|^2$. Sums over $r$ are over $\F_p^n$ unless stated otherwise.
For a real function $h$ we have $\widehat h(-r)=\ol{\widehat h(r)}$. An equation
$c_1x_1+\dots+c_\ell x_\ell=0$ is identified with its coefficient vector, and $t_c$ denotes
the corresponding solution density.

\section{Preliminaries}

\subsection{The deviation form}

Throughout this subsection $k\ge5$ is odd, $L\in\Z^{2\times k}$ has columns $v_1,\dots,v_k$,
and $D_{ij}=\det(v_i,v_j)$. For each $i$ we write $E_i$ for the equation
$\sum_{j\ne i}D_{ij}x_j=0$ in the $k-1$ variables $x_j$, $j\ne i$. It lies in the row span
of $L$: if $v_i=(\alpha_i,\beta_i)$, then $\alpha_i$ times the second row minus $\beta_i$
times the first row has $j$-th entry $D_{ij}$.

\begin{lemma}\label{lem:reduction}
Let $p$ be a prime with $p\nmid D_{ij}$ for all $i\ne j$. For $h\colon\F_p^n\to\R$ with
$\E h=0$ put
\[
\Phi_L(h)=\sum_{i=1}^k t_{E_i}(h).
\]
Let $f\colon\F_p^n\to[0,1]$, $c=\E f-\tfrac12$ and $h=f-\E f$. Then
\begin{equation}\label{eq:reduction}
t_L(f)+t_L(1-f)=2^{1-k}\sum_{\substack{0\le j\le k-3\\ j\ \mathrm{even}}}\binom kj(2c)^j+k\,c^{\,k-1}+\Phi_L(h).
\end{equation}
Consequently $L$ is common over $\F_p$ if and only if $\Phi_L(h)\ge0$ for all $n\ge1$ and all
$h\colon\F_p^n\to\R$ with $\E h=0$.
\end{lemma}

\begin{proof}
Let $V\subseteq(\F_p^n)^k$ be the solution space of $L$. For $B\subseteq[k]$ the projection
of $V$ to the coordinates in $B$ is a homomorphism, hence uniform on its image, and its
image consists of the $y\in(\F_p^n)^B$ with $\sum_{j\in B}w_jy_j=0$ for every vector $w$ of
the row span of $L$ over $\F_p$ that is supported in $B$. A vector of the row span vanishing
at two coordinates $i\ne j$ is zero, because $D_{ij}\not\equiv0$. So for $|B|\le k-2$ the
variables $x_j$, $j\in B$, are independent and uniform, and for $B=[k]\setminus\{i\}$ the
projection is uniform on the solutions of $E_i$.

Put $g=f-\tfrac12=c+h$. Expanding the products,
\[
t_L(\tfrac12+g)+t_L(\tfrac12-g)=\sum_{B\subseteq[k]}2^{|B|-k}\bigl(1+(-1)^{|B|}\bigr)\,
\E_{\mathbf x\in V}\prod_{j\in B}g(x_j).
\]
Sets of odd size cancel. A set of even size $j\le k-3$ contributes
$2^{1-k}(2c)^j$. For $B=[k]\setminus\{i\}$ the average is $t_{E_i}(c+h)$. Expanding again,
every term containing between $1$ and $k-2$ factors $h$ vanishes, since any $k-2$ variables
of $E_i$ are independent and $\E h=0$. So $t_{E_i}(c+h)=c^{k-1}+t_{E_i}(h)$, which
gives~\eqref{eq:reduction}.

In~\eqref{eq:reduction} the term $j=0$ equals $2^{1-k}$ and the other terms in $c$ are
nonnegative, as $k-1$ is even. So $\Phi_L\ge0$ implies commonness. Conversely, if
$\Phi_L(h)<0$ for some $h$ with $\E h=0$, let $\lambda=1/(2\max|h|)$ and $f=\tfrac12+\lambda h$.
Then $t_L(f)+t_L(1-f)=2^{1-k}+\lambda^{k-1}\Phi_L(h)<2^{1-k}$.
\end{proof}

Lemma~\ref{lem:reduction} is essentially \cite[Lemma~4.2]{KLM2}; we have included the short
proof because the identity~\eqref{eq:reduction} is used again in Section~\ref{sec:small}.

\begin{lemma}\label{lem:fourier}
Let $c\in\Z^\ell$ with some $c_j\not\equiv0\pmod p$, and let $h\colon\F_p^n\to\R$. Then
\[
t_c(h)=\sum_{r}\ \prod_{j=1}^{\ell}\widehat h(c_jr).
\]
\end{lemma}

\begin{proof}
The equation has $p^{n(\ell-1)}$ solutions, and
$1_{c\cdot\mathbf x=0}=p^{-n}\sum_re_p\bigl(r\cdot(c_1x_1+\dots+c_\ell x_\ell)\bigr)$. Hence
$t_c(h)=\sum_r\prod_j\E_xh(x)e_p(c_jr\cdot x)=\sum_r\prod_j\widehat h(-c_jr)$, and we replace
$r$ by $-r$.
\end{proof}

By Lemmas~\ref{lem:reduction} and~\ref{lem:fourier}, for $h$ of mean zero,
\begin{equation}\label{eq:Phi}
\Phi_L(h)=\sum_{r\ne0}\ \sum_{i=1}^k\ \prod_{j\ne i}\widehat h(D_{ij}r).
\end{equation}

\subsection{Templates}

The following notion is a one-dimensional form of the Fourier templates of \cite{DLZ},
indexed by rational numbers so that rescaling is free. It is used only for the results on
uncommonness.

\begin{definition*}
A \emph{template} is a function $a\colon\Q^\times\to\C$ with finite support and
$a(-\rho)=\ol{a(\rho)}$. For $L$ as above with all $D_{ij}\ne0$ put
\[
\Phi_L(a)=\sum_{i=1}^k\ \sum_{\rho\in\Q^\times}\ \prod_{j\ne i}a(D_{ij}\rho).
\]
\end{definition*}

The sum is finite and real, since the terms for $\rho$ and $-\rho$ are conjugate. It does not
change if $a$ is replaced by $\rho\mapsto a(\lambda\rho)$ with $\lambda\in\Q^\times$, or if the
coefficient vector of an equation $E_i$ is multiplied by a nonzero rational number.

\begin{lemma}[Transfer]\label{lem:transfer}
If $\Phi_L(a)<0$ for some template $a$, then $L$ is uncommon over $\F_p$ for all sufficiently
large primes $p$.
\end{lemma}

\begin{proof}
After rescaling, the support $S$ of $a$ consists of integers in $[-M,M]$. Let
$C=\max|D_{ij}|$ and let $p>2CM$. Define $h\colon\F_p\to\R$ by
$h(x)=\sum_{s\in S}a(s)e_p(sx)$. It is real and has mean zero, $\widehat h(s)=a(s)$ for
$s\in S$, and $\widehat h$ vanishes at all other residues. Fix $i$. If $\rho\in\Q^\times$ and
$D_{ij}\rho\in S$ for all $j\ne i$, then the denominator of $\rho$ is prime to $p$, the
residue $r=\rho\bmod p$ satisfies $\widehat h(D_{ij}r)=a(D_{ij}\rho)$, and distinct such
$\rho$ give distinct $r$ because $2M<p$. Conversely let $r\in\F_p^\times$ with
$\widehat h(D_{ij}r)\ne0$ for all $j\ne i$, and let $s_j\in S$ be the integer with
$s_j\equiv D_{ij}r$. For $j,j'\ne i$ we have $D_{ij'}s_j\equiv D_{ij}s_{j'}\pmod p$, and both
sides are at most $CM$ in absolute value, so they are equal. Thus $\rho=s_j/D_{ij}$ does not
depend on $j$, and $r=\rho\bmod p$. By~\eqref{eq:Phi}, $\Phi_L(h)=\Phi_L(a)<0$, and
Lemma~\ref{lem:reduction} applies.
\end{proof}

\section{The chain inequality}

For a finite sequence $z=(z_1,\dots,z_N)$ of real numbers, extended by $z_n=0$ for
$n\notin\{1,\dots,N\}$, put
\[
K(z)=\sum_{n}\Bigl(\tfrac14z_n^2-\tfrac12z_nz_{n+1}+\tfrac12z_nz_{n+2}\Bigr).
\]
For a sequence $z=(z_n)_{n\in\Z/N}$ indexed by a cyclic group we write $K^{\circ}(z)$ for the
same sum over $n\in\Z/N$.

\begin{lemma}[Chain inequality]\label{lem:chain}
Let $K$ and $K^{\circ}$ be as above.
\begin{enumerate}[label=\textup{(\alph*)}]
\item If $z_1,\dots,z_N\ge0$ and $z_0=0$, then
\[
K(z)\ \ge\ \tfrac14\max(z_N-z_{N-1},0)^2\ \ge\ 0 .
\]
\item If $z_n\ge0$ for all $n\in\Z/N$, then $K^{\circ}(z)\ge0$.
\end{enumerate}
\end{lemma}

\begin{proof}
(a) Let $W(a,b)=\tfrac14\max(b-a,0)^2$, and let $K_n$ be the value of $K$ on
$(z_1,\dots,z_n)$. Then $K_1=\tfrac14z_1^2=W(0,z_1)$, and
\[
K_{n+1}=K_n+\tfrac14c^2-\tfrac12bc+\tfrac12ac,\qquad(a,b,c)=(z_{n-1},z_n,z_{n+1}).
\]
So by induction it suffices to show that for all $a,b,c\ge0$,
\begin{equation}\label{eq:step}
W(a,b)+\tfrac14c^2-\tfrac12bc+\tfrac12ac\ \ge\ W(b,c).
\end{equation}
There are four cases.
If $c\le b$ and $a\ge b$, the left side is at least $\tfrac14c^2+\tfrac12c(a-b)\ge0=W(b,c)$.
If $c\le b$ and $a<b$, the left side is $\tfrac14(b-a-c)^2\ge0=W(b,c)$.
If $c>b$ and $a\ge b$, the difference of the two sides is $\tfrac12ac-\tfrac14b^2\ge\tfrac14b^2$.
If $c>b$ and $a<b$, the difference is $\tfrac14(b-a)^2-\tfrac14b^2+\tfrac12ac=\tfrac14a^2+\tfrac12a(c-b)\ge0$.

(b) Extend $z$ periodically and, for $T\ge1$, apply (a) to $(z_1,\dots,z_{TN})$. The open
chain misses the three products that cross its end, so
\[
0\le K(z_1,\dots,z_{TN})=T\,K^{\circ}(z)+\tfrac12z_Nz_1-\tfrac12z_{N-1}z_1-\tfrac12z_Nz_2
\le T\,K^{\circ}(z)+\tfrac12z_Nz_1 .
\]
Dividing by $T$ and letting $T\to\infty$ gives $K^{\circ}(z)\ge0$.
\end{proof}

\begin{remark}\label{rem:spn}
Equality holds in (a) for sequences such as $(1,1)$, $(1,2,1)$ and $(a,a+c,c)$. The form $K$
is not positive semidefinite: for real sequences $K(z)=\int_0^1|\widehat z(\vartheta)|^2\kappa(\vartheta)\,d\vartheta$
with $\kappa(\vartheta)=\cos^2(2\pi\vartheta)-\tfrac12\cos(2\pi\vartheta)-\tfrac14$, and
$\min\kappa=-\tfrac5{16}$. Nor is $K$ the sum of a positive semidefinite translation-invariant
form and a translation-invariant form $\sum_{d\ge0}\nu_d\sum_nz_nz_{n+d}$ with all
$\nu_d\ge0$. Indeed, the symbol $\nu(\vartheta)=\nu_0+\sum_{d\ge1}\nu_d\cos(2\pi d\vartheta)$ of
such a form would satisfy $\nu\le\kappa$, hence $\nu(0)\le\kappa(0)=\tfrac14$ and
$\nu\ge-\nu(0)\ge-\tfrac14$ everywhere, while $\kappa$ takes the value $-\tfrac5{16}$. So
Lemma~\ref{lem:chain} is not a consequence of the Cauchy--Schwarz inequality together with
the positivity of the products $z_nz_{n+d}$.
\end{remark}

\begin{lemma}[Two shifts]\label{lem:twoshift}
Let $X$ be a set, let $\alpha,\beta\colon X\to X$ be commuting bijections, and let
$x\colon X\to[0,\infty)$ have finite support. Then
\[
Q_{\alpha,\beta}(x)=\sum_{s\in X}\Bigl[\tfrac12x_s^2-\tfrac12x_sx_{\alpha s}-\tfrac12x_sx_{\beta s}+x_{\alpha s}x_{\beta s}\Bigr]\ \ge\ 0 .
\]
\end{lemma}

\begin{proof}
Let $\gamma=\beta\alpha^{-1}$. For $s\in X$ define sites $w_n=w_n(s)$, $n\in\Z$, by
\[
w_{2m+1}=\gamma^ms,\qquad w_{2m}=\gamma^m\alpha s ,
\]
so that the chain reads $\dots,\alpha s,\ s,\ \beta s,\ \gamma s,\ \beta\gamma s,\dots$.
Then $w_{2m}=\alpha w_{2m+1}$, $w_{2m+2}=\beta w_{2m+1}$ and $w_{n+2}=\gamma w_n$. Put
$z_n=x_{w_n}$. If the orbit of $s$ under $\gamma$ is infinite, $(z_n)$ has finite support,
and we let $K_s=K(z)$. If the orbit has $\ell$ elements, $(z_n)$ has period $2\ell$, and we
let $K_s=K^{\circ}(z)$ with $z$ indexed by $\Z/2\ell$. In both cases $K_s\ge0$ by
Lemma~\ref{lem:chain}, and $K_s$ depends only on the orbit of $s$. We claim that
\begin{equation}\label{eq:chainsum}
Q_{\alpha,\beta}(x)=\sum_{\text{orbits of }\gamma}K_s ,
\end{equation}
with one $s$ chosen in each orbit. Split the sum defining $K_s$ into odd and even $n$. The
term $n=2m+1$, with $t=\gamma^ms$, is $\tfrac14x_t^2-\tfrac12x_tx_{\beta t}+\tfrac12x_tx_{\gamma t}$.
The term $n=2m$ is $\tfrac14x_{\alpha t}^2-\tfrac12x_{\alpha t}x_t+\tfrac12x_{\alpha t}x_{\gamma\alpha t}$.
As $s$ runs over representatives of the orbits and $m$ over $\Z$, respectively $\Z/\ell$,
the point $t$ runs over $X$ once. So the right side of~\eqref{eq:chainsum} is
\[
\sum_{t\in X}\Bigl[\tfrac14x_t^2+\tfrac14x_{\alpha t}^2-\tfrac12x_tx_{\beta t}-\tfrac12x_tx_{\alpha t}
+\tfrac12x_tx_{\gamma t}+\tfrac12x_{\alpha t}x_{\gamma\alpha t}\Bigr].
\]
Since $\alpha$ is a bijection, $\sum_tx_{\alpha t}^2=\sum_tx_t^2$ and
$\sum_tx_{\alpha t}x_{\gamma\alpha t}=\sum_tx_tx_{\gamma t}=\sum_tx_{\alpha t}x_{\beta t}$.
This gives~\eqref{eq:chainsum}.
\end{proof}

\section{Proof of Theorem~\ref{thm:main} for large primes}\label{sec:proof}

For integers $v>u\ge1$ let $M(u,v)$ be the system
\[
M(u,v)=\begin{pmatrix}1&1&-1&-1&0\\ u&-u&v&0&-v\end{pmatrix},
\]
so that $\Lone=M(1,3)$ and $\Ltwo=M(2,3)$.

\begin{lemma}\label{lem:step1}
Let $v>u\ge1$ and let $p$ be a prime not dividing $2uv(u+v)(v-u)$. Let $h\colon\F_p^n\to\R$
have mean zero, $a_r=\widehat h(r)$ and $x_r=|a_r|^2$. Then
\[
\Phi_{M(u,v)}(h)=\sum_{r\ne0}\Bigl[x_r^2+x_{ur}x_{vr}+\re\bigl(w_1w_2+w_1w_3+w_2\ol{w_3}\bigr)\Bigr],
\]
where $w_1=a_{(u+v)r}\ol{a_{vr}}$, $w_2=a_{(v-u)r}\ol{a_{vr}}$ and $w_3=a_{ur}\ol{a_{2ur}}$, and
\begin{equation}\label{eq:drop}
\Phi_{M(u,v)}(h)\ \ge\ \sum_{r\ne0}\Bigl[x_r^2+x_{ur}x_{vr}
-\tfrac12\bigl(x_{vr}x_{(u+v)r}+x_{vr}x_{(v-u)r}+x_{ur}x_{2ur}\bigr)\Bigr].
\end{equation}
\end{lemma}

\begin{proof}
The columns are $(1,u),(1,-u),(-1,v),(-1,0),(0,-v)$. The ten minors are
\begin{gather*}
D_{12}=-2u,\quad D_{13}=u+v,\quad D_{14}=u,\quad D_{23}=v-u,\quad D_{24}=-u,\\
D_{15}=D_{25}=-v,\quad D_{34}=D_{35}=D_{45}=v,
\end{gather*}
so they are nonzero modulo $p$, and up to scaling the five equations are
\begin{align*}
E_5&=(1,1,-1,-1), & E_4&=(u,-u,v,-v), & E_3&=(u+v,\ v-u,\ -v,\ -v),\\
E_1&=(-2u,\ u+v,\ u,\ -v), & E_2&=(2u,\ v-u,\ -u,\ -v).
\end{align*}
By~\eqref{eq:Phi} and $a_{-r}=\ol{a_r}$, the equations $E_5$ and $E_4$ contribute
$\sum x_r^2$ and $\sum x_{ur}x_{vr}$, while $E_3,E_1,E_2$ contribute $\sum w_1w_2$,
$\sum w_1w_3$ and $\sum w_2\ol{w_3}$. The total is real, which gives the first formula.
With $(u_1,u_2,u_3)=(\ol{w_1},w_2,w_3)$ we have
$\re(w_1w_2+w_1w_3+w_2\ol{w_3})=\re(\ol{u_1}u_2+\ol{u_1}u_3+\ol{u_2}u_3)$, and
\[
\re(\ol{u_1}u_2+\ol{u_1}u_3+\ol{u_2}u_3)=\tfrac12|u_1+u_2+u_3|^2-\tfrac12\bigl(|u_1|^2+|u_2|^2+|u_3|^2\bigr)
\ \ge\ -\tfrac12\bigl(|w_1|^2+|w_2|^2+|w_3|^2\bigr).
\]
Since $|w_1|^2=x_{(u+v)r}x_{vr}$, $|w_2|^2=x_{(v-u)r}x_{vr}$ and $|w_3|^2=x_{ur}x_{2ur}$,
this is~\eqref{eq:drop}.
\end{proof}

\begin{proof}[Proof of Theorem~\ref{thm:main} for $\Lone$, $p\ge5$, and for $\Ltwo$, $p\ge7$]
Let $h$ have mean zero. By Lemma~\ref{lem:reduction} it suffices to show $\Phi_L(h)\ge0$.
Let $X=\F_p^n\setminus\{0\}$ and $x_r=|\widehat h(r)|^2$. Multiplication by an integer prime
to $p$ is a bijection of $X$, and sums over $X$ may be re-indexed accordingly.

For $\Lone=M(1,3)$ the prime $p$ does not divide $2\cdot3\cdot4\cdot2$, and the right side
of~\eqref{eq:drop} is
\[
R_1=\sum_{r\in X}\Bigl[x_r^2+x_rx_{3r}-\tfrac12x_rx_{2r}-\tfrac12x_{2r}x_{3r}-\tfrac12x_{3r}x_{4r}\Bigr].
\]
Let $\alpha s=2^{-1}s$ and $\beta s=3\cdot2^{-1}s$. Substituting $s=2r$,
\[
Q_{\alpha,\beta}(x)=\sum_{r\in X}\Bigl[\tfrac12x_{r}^2-\tfrac12x_{2r}x_r-\tfrac12x_{2r}x_{3r}+x_rx_{3r}\Bigr],
\]
and therefore
\[
R_1=Q_{\alpha,\beta}(x)+\tfrac12\sum_{r\in X}x_r^2-\tfrac12\sum_{r\in X}x_{3r}x_{4r}
=Q_{\alpha,\beta}(x)+\tfrac14\sum_{r\in X}(x_{3r}-x_{4r})^2\ \ge\ 0
\]
by Lemma~\ref{lem:twoshift}.

For $\Ltwo=M(2,3)$ the prime $p$ does not divide $2\cdot2\cdot3\cdot5$, and the right side
of~\eqref{eq:drop} is
\[
R_2=\sum_{r\in X}\Bigl[x_r^2+x_{2r}x_{3r}-\tfrac12x_rx_{3r}-\tfrac12x_{3r}x_{5r}-\tfrac12x_{2r}x_{4r}\Bigr].
\]
Let $\alpha s=2s$ and $\beta s=3s$. Since $\sum_rx_{2r}x_{4r}=\sum_rx_rx_{2r}$,
\[
R_2=Q_{\alpha,\beta}(x)+\tfrac12\sum_{r\in X}x_r^2-\tfrac12\sum_{r\in X}x_{3r}x_{5r}
=Q_{\alpha,\beta}(x)+\tfrac14\sum_{r\in X}(x_{3r}-x_{5r})^2\ \ge\ 0 .\qedhere
\]
\end{proof}

\begin{remark}\label{rem:family}
The argument explains why $M(1,3)$ and $M(2,3)$ are singled out. In~\eqref{eq:drop} the
positive product joins frequencies in the ratio $v/u$, and the three negative products join
frequencies in the ratios $2$, $(u+v)/v$ and $v/(v-u)$. One half of $\sum x_r^2$ and one
negative product always form a square. The remaining terms form a two-shift form
$Q_{\alpha,\beta}$ exactly when the positive ratio is the product or a quotient of the
other two negative ratios. With $t=v/u>1$ and the three ratios $2$, $1+1/t$ and $t/(t-1)$,
this gives nine equations for $t$. Their only rational solutions with $t>1$ are $t=3$, from
$v/u=2\cdot v/(v-u)$, and $t=\tfrac32$, from $v/u=\tfrac12\cdot v/(v-u)$; the other seven
equations have the solution $t=1$, an irrational solution, or no solution with $t>1$. The
positive ratio equals one of the negative ratios only for $v=2u$. Then the positive product
absorbs that negative product, each of the other two is at most $\sum x_r^2$ by the
Cauchy--Schwarz inequality, and the right side of~\eqref{eq:drop} is nonnegative at once; up
to the order of the columns, $M(1,2)$ is the second system in \cite[Theorem~1.10(1)]{DLZ}. By \cite[Theorem~1.10]{DLZ} the other systems
$M(u,v)$ with coprime $v>u\ge1$ are uncommon, so for them the right side of~\eqref{eq:drop}
takes negative values.
\end{remark}

\section{Small primes}\label{sec:small}

We complete the proof of Theorem~\ref{thm:main}. Throughout, $f\colon\F_p^n\to[0,1]$,
$\alpha=\E f$, $\beta=1-\alpha$ and $h=f-\alpha$. Note that $\E h^2\le\alpha\beta\le\tfrac14$,
because $f^2\le f$.

\subsection{The prime $2$}
Modulo $2$ the solutions of $\Lone$ are given by $x_4=x_5=x_1+x_2+x_3$, and those of $\Ltwo$
by $x_5=x_3$, $x_4=x_1+x_2+x_3$. In both cases
\[
t_L(f)=\E_{y_1+y_2+y_3+y_4=0}f(y_1)f(y_2)f(y_3)f(y_4)^2=\sum_r\widehat f(r)^3\,\widehat{f^2}(r),
\]
where the Fourier coefficients are real. We have $\widehat f(0)=\alpha$,
$\widehat{f^2}(0)=\alpha^2+\E h^2$, and for $r\ne0$, $\widehat f(r)=\widehat h(r)$ and
$\widehat{f^2}(r)=2\alpha\widehat h(r)+\widehat{h^2}(r)$. Replacing $f$ by $1-f$ replaces
$(\alpha,h)$ by $(\beta,-h)$. Adding the two expressions, the terms with $\widehat{h^2}(r)$
cancel and
\[
t_L(f)+t_L(1-f)=\alpha^5+\beta^5+(\alpha^3+\beta^3)\E h^2+2\sum_{r\ne0}\widehat h(r)^4\ \ge\ \alpha^5+\beta^5\ \ge\ 2^{-4}.
\]

\subsection{The prime $3$}
Modulo $3$ both systems reduce to $x_1=x_2$, $x_1+x_3+x_4=0$, with $x_5$ free. Write
$\Lambda(g_1,g_2,g_3)=\E_{x+y+z=0}g_1(x)g_2(y)g_3(z)$, so that
$t_L(f)=\alpha\Lambda(f^2,f,f)$. If one of the three functions is constant and another has
mean zero, then $\Lambda$ vanishes. Hence
\[
\Lambda(f^2,f,f)=\alpha^2\E f^2+\Lambda(f^2,h,h)=\alpha^4+\alpha^2\E h^2+2\alpha\Lambda(h,h,h)+\Lambda(h^2,h,h).
\]
Adding the same expression for $1-f$ and using $\alpha+\beta=1$,
\[
t_L(f)+t_L(1-f)=\alpha^5+\beta^5+(\alpha^3+\beta^3)\E h^2+\Lambda\bigl(h^2+2(\alpha-\beta)h,\,h,\,h\bigr).
\]
Since $h^2+2(\alpha-\beta)h=(f-\beta)^2-(\alpha-\beta)^2$, the last term equals
$\Lambda((f-\beta)^2,h,h)$. By the Cauchy--Schwarz inequality
$|\E_{y+z=-x}h(y)h(z)|\le\E h^2$ for every $x$, so
\[
\Lambda\bigl((f-\beta)^2,h,h\bigr)\ \ge\ -\E(f-\beta)^2\cdot\E h^2=-\bigl(\E h^2+(\alpha-\beta)^2\bigr)\E h^2 .
\]
With $\alpha^3+\beta^3=1-3\alpha\beta$, $(\alpha-\beta)^2=1-4\alpha\beta$ and
$\E h^2\le\alpha\beta$ we get
\[
t_L(f)+t_L(1-f)\ \ge\ \alpha^5+\beta^5+\E h^2\bigl(\alpha\beta-\E h^2\bigr)\ \ge\ 2^{-4}.
\]

\subsection{The prime $5$ and the system $\Ltwo$}
For $\Lone$ the prime $5$ is covered by Section~\ref{sec:proof}. For $\Ltwo$ the minor
$D_{13}=5$ vanishes modulo $5$ and the other nine minors do not. The vector of the row span
vanishing at $x_1$ is $(0,1,0,2,2)$ modulo $5$, and it also vanishes at $x_3$. So every pair
of variables is still independent, the sets $[5]\setminus\{5\}$, $[5]\setminus\{4\}$ and
$[5]\setminus\{2\}$ carry the equations $(1,1,-1,-1)$, $(2,-2,3,-3)$ and $(4,1,-2,-3)$, and on
each of $[5]\setminus\{1\}$ and $[5]\setminus\{3\}$ the projection of the solution space
consists of a free variable and a solution of $x_2+2x_4+2x_5=0$. Let $c=\alpha-\tfrac12$,
$a_r=\widehat h(r)$, $x_r=|a_r|^2$ and $T=\sum_{r\ne0}a_ra_{2r}^2$, which is the solution
density of $x_2+2x_4+2x_5=0$ for $h$. Expanding as in the proof of
Lemma~\ref{lem:reduction},
\[
t_{\Ltwo}(f)+t_{\Ltwo}(1-f)=\tfrac1{16}+\tfrac52c^2+5c^4+2cT+\sum_{r\ne0}\Bigl[x_r^2+x_{2r}x_{3r}+\re\bigl(a_ra_{4r}\ol{a_{2r}}\,\ol{a_{3r}}\bigr)\Bigr].
\]
The real part is at least $-\tfrac12(x_rx_{4r}+x_{2r}x_{3r})$, and
$\sum_rx_rx_{4r}\le\sum_rx_r^2$, so the last sum is at least $\tfrac12\sum_{r\ne0}x_r^2$. By
the Cauchy--Schwarz inequality and Parseval's identity,
$T^2\le\sum_r|a_r|^2\sum_rx_{2r}^2=\E h^2\sum_rx_r^2\le\tfrac14\sum_rx_r^2$, hence
$2cT\ge-\tfrac52c^2-\tfrac25T^2\ge-\tfrac52c^2-\tfrac1{10}\sum_rx_r^2$. Therefore
\[
t_{\Ltwo}(f)+t_{\Ltwo}(1-f)\ \ge\ \tfrac1{16}+5c^4+\tfrac25\sum_{r\ne0}x_r^2\ \ge\ \tfrac1{16}.
\]
This completes the proof of Theorem~\ref{thm:main}. Corollary~\ref{cor:class} follows from
Theorem~\ref{thm:main} and \cite[Theorem~1.10]{DLZ}.

\section{Stability}\label{sec:stab}

\subsection{A gap for $\Lone$}

For $P,Q,S\ge0$ put
\begin{align*}
\Delta(P,Q,S)&=\max\bigl(0,\ 2\max(P,Q,S)-P-Q-S\bigr),\\
G(P,Q,S)&=\tfrac12(P^2+Q^2+S^2)-\tfrac12\Delta(P,Q,S)^2 .
\end{align*}

\begin{lemma}\label{lem:triangle}
Let $u_1,u_2,u_3\in\C$ have moduli $P,Q,S$. Then
$\re(\ol{u_1}u_2+\ol{u_1}u_3+\ol{u_2}u_3)\ge-G(P,Q,S)$.
\end{lemma}

\begin{proof}
The left side is $\tfrac12|u_1+u_2+u_3|^2-\tfrac12(P^2+Q^2+S^2)$, and
$|u_1+u_2+u_3|\ge\Delta(P,Q,S)$ by the triangle inequality.
\end{proof}

\begin{lemma}[Local inequality]\label{lem:local}
Let
\[
\ell(a,b,c,d,e)=\tfrac1{100}a^2+\tfrac{11}{50}ab+\tfrac{57}{100}ac+\tfrac15b^2+\tfrac7{50}bd
+\tfrac{43}{100}be+\tfrac{13}{25}c^2-\tfrac9{25}ce+\tfrac7{40}d^2+\tfrac{19}{200}e^2 .
\]
For all real $a,b,c,d,e\ge0$,
\[
\ell(a,b,c,d,e)-G\bigl(\sqrt{ab},\sqrt{bc},\sqrt{cd}\bigr)\ \ge\ \tfrac1{200}\bigl(a^2+b^2+c^2+d^2+e^2\bigr).
\]
\end{lemma}

\begin{proof}[Proof (computer-assisted)]
The difference of the two sides is a convex quadratic polynomial in $e$, equal to
$\tfrac9{100}e^2+e(\tfrac{43}{100}b-\tfrac9{25}c)$ plus terms free of $e$. Its minimum over
$e\ge0$ is $-\tfrac{25}9\max(0,\tfrac9{25}c-\tfrac{43}{100}b)^2$. Writing $a=A^2$, $b=B^2$,
$c=C^2$, $d=D^2$, it remains to show that
\begin{multline*}
F(A,B,C,D)=\tfrac1{200}a^2+\tfrac{11}{50}ab+\tfrac{57}{100}ac+\tfrac{39}{200}b^2+\tfrac7{50}bd
+\tfrac{103}{200}c^2+\tfrac{17}{100}d^2\\
-\tfrac{25}9\max\bigl(0,\tfrac9{25}c-\tfrac{43}{100}b\bigr)^2-G(AB,BC,CD)
\end{multline*}
is nonnegative for $A,B,C,D\ge0$. The function $F$ is homogeneous of degree $4$, so it
suffices to consider the four faces of the unit cube on which one of $A,B,C,D$ equals $1$.
On a box $\prod[A_0,A_1]\times\dots$ a lower bound for $F$ is obtained by evaluating the terms
with positive coefficients at the lower endpoints, the term $\max(\cdot)^2$ at $(C_1,B_0)$,
and by bounding $G$ from above by
$\tfrac12(P_1^2+Q_1^2+S_1^2)-\tfrac12\max(0,P_0-Q_1-S_1,Q_0-P_1-S_1,S_0-P_1-Q_1)^2$, where
$P_0=A_0B_0$, $P_1=A_1B_1$ and similarly for $Q=BC$ and $S=CD$. Starting from each face, a box
on which this bound is not positive is bisected in its three free coordinates. All endpoints
are dyadic rationals, and the bound, multiplied by a common denominator, is evaluated in
integer arithmetic. The procedure terminates after examining $701\,500$ boxes, with at most
nine levels of bisection.
\end{proof}

\begin{proof}[Proof of Theorem~\ref{thm:gap}]
Let $p\ge5$, let $h=f-\E f$, $a_r=\widehat h(r)$ and $x_r=|a_r|^2$. By
Lemma~\ref{lem:step1} with $(u,v)=(1,3)$ and Lemma~\ref{lem:triangle}, applied to
$(u_1,u_2,u_3)=(\ol{w_1},w_2,w_3)$,
\[
\Phi_{\Lone}(h)\ \ge\ \sum_{r\ne0}\Bigl[x_r^2+x_rx_{3r}-G\bigl(\sqrt{x_rx_{2r}},\sqrt{x_{2r}x_{3r}},\sqrt{x_{3r}x_{4r}}\bigr)\Bigr],
\]
since $G$ is symmetric and the moduli of $w_3,w_2,w_1$ are the three square roots. Put
\[
\ell_r=\ell(x_r,x_{2r},x_{3r},x_{4r},x_{6r}).
\]
Re-indexing the sums over $r\ne0$,
\[
\sum_{r\ne0}\ell_r=\bigl(\tfrac1{100}+\tfrac15+\tfrac{13}{25}+\tfrac7{40}+\tfrac{19}{200}\bigr)\sum x_r^2
+\bigl(\tfrac{11}{50}+\tfrac7{50}-\tfrac9{25}\bigr)\sum x_rx_{2r}
+\bigl(\tfrac{57}{100}+\tfrac{43}{100}\bigr)\sum x_rx_{3r},
\]
which is $\sum x_r^2+\sum x_rx_{3r}$. Hence, by Lemma~\ref{lem:local},
\[
\Phi_{\Lone}(h)\ \ge\ \sum_{r\ne0}\bigl[\ell_r-G(\cdots)\bigr]\ \ge\ \tfrac1{200}\sum_{r\ne0}\bigl(x_r^2+x_{2r}^2+x_{3r}^2+x_{4r}^2+x_{6r}^2\bigr)=\tfrac1{40}\sum_{r\ne0}x_r^2 .
\]
The theorem follows from~\eqref{eq:reduction}, in which the terms in $c$ are nonnegative,
and from $\sum_{r\ne0}x_r^2=\|h\|_{U^2}^4$.
\end{proof}

\subsection{No gap for $\Ltwo$}

\begin{proof}[Proof of Proposition~\ref{prop:nogap}]
For $N\ge2$ let $a$ be the template with $a(\pm3^j5^k)=(-1)^k$ for $0\le j,k<N$ and
$a=0$ elsewhere. By Lemma~\ref{lem:step1}, read for templates,
\[
\Phi_{\Ltwo}(a)=\sum_{\rho\in\Q^\times}\Bigl[|a_\rho|^4+|a_{2\rho}|^2|a_{3\rho}|^2
+\re\bigl(a_\rho a_{5\rho}\ol{a_{3\rho}}^{\,2}+a_\rho a_{4\rho}\ol{a_{2\rho}}\,\ol{a_{3\rho}}
+a_{2\rho}a_{5\rho}\ol{a_{3\rho}}\,\ol{a_{4\rho}}\bigr)\Bigr].
\]
The support of $a$ consists of odd integers, so it never contains both $\rho$ and $2\rho$,
nor both $2\rho$ and $4\rho$, and it contains $2\rho$ and $3\rho$ for no $\rho$. Hence only
the first and the third term survive. The first gives $2N^2$. The third is nonzero when
$\rho=\pm3^j5^k$ with $0\le j,k<N-1$, and then it equals $(-1)^k(-1)^{k+1}=-1$. So
$\Phi_{\Ltwo}(a)=2N^2-2(N-1)^2=4N-2$, while $\sum_\rho|a_\rho|^4=2N^2$. For large $p$ the proof
of Lemma~\ref{lem:transfer} gives $h\colon\F_p\to\R$ of mean zero with
$\Phi_{\Ltwo}(h)=4N-2$ and $\|h\|_{U^2}^4=2N^2$. With $f=\tfrac12+\lambda h$ and
$\lambda=1/(2\max|h|)$, Lemma~\ref{lem:reduction} gives
$t_{\Ltwo}(f)+t_{\Ltwo}(1-f)=\tfrac1{16}+\tfrac{2N-1}{N^2}\|f-\tfrac12\|_{U^2}^4$. Take
$N>2/\eps$.
\end{proof}

\subsection{Equality for $\Ltwo$}

\begin{proof}[Proof of Proposition~\ref{prop:equal}]
Since $5\in H\setminus H^2$, the cyclic group $H$ has even order, and its quadratic
character $\chi_H\colon H\to\{\pm1\}$, the homomorphism with kernel $H^2$, satisfies
$\chi_H(5)=-1$ and $\chi_H(3)^2=1$. Let $\chi$ be a character of $\F_p^\times$ extending
$\chi_H$, fix $g\in\F_p^\times$, let $C=gH$, and choose $\kappa\in\C$ with $|\kappa|=1$ and
$\kappa^2\chi(-1)\chi(g)^2=1$. Define $a\colon\F_p\to\C$ by $a(r)=\kappa\chi(r)$ for $r\in C$ and
$a(r)=0$ otherwise. For $r=gh\in C$ we have $-r\in C$ and
$a(-r)/\ol{a(r)}=\kappa^2\chi(-1)\chi(g)^2\chi(h)^2=1$, so $h(x)=\sum_ra(r)e_p(rx)$ is a real
function with $\widehat h=a$. It has mean zero because $0\notin C$, and it is not zero.

We compute $\Phi_{\Ltwo}(h)$ by~\eqref{eq:Phi}, with the five equations of
Lemma~\ref{lem:step1} for $(u,v)=(2,3)$:
\[
(1,1,-1,-1),\quad(2,-2,3,-3),\quad(5,1,-3,-3),\quad(-4,5,2,-3),\quad(4,1,-2,-3).
\]
The term of an equation at $r$ vanishes unless all its coefficients times $r$ lie in $C$,
which forces all ratios of its coefficients to lie in $H$. The ratios $2/3$, $2/5$ and $-2$
are not in $H$, so the second, fourth and fifth equations contribute nothing. For the first
and the third equation the condition is $r\in C$. There, the first contributes
$|a(r)|^4=1$, and the third contributes
\[
a(5r)\,a(r)\,\ol{a(3r)}^{\,2}=\chi(5)\chi(3)^{-2}\,\chi(r)^2\,\ol{\chi(r)}^{\,2}=-1 .
\]
Hence $\Phi_{\Ltwo}(h)=0$. Since $p\ge7$ divides none of the minors of $\Ltwo$,
Lemma~\ref{lem:reduction} with $f=\tfrac12+\lambda h$ and $\lambda=1/(2\max|h|)$ gives
$t_{\Ltwo}(f)+t_{\Ltwo}(1-f)=\tfrac1{16}$.

For the five primes take $H=(\F_p^\times)^e$, the subgroup of index $e$, and put $m=(p-1)/e$.
Then $x\in H$ if and only if $x^m\equiv1$, and $5\in H\setminus H^2$ if and only if in
addition $5^{m/2}\not\equiv1$. The hypotheses follow from the congruences below, each of which
can be checked by repeated squaring:
\begin{center}
\begin{tabular}{rrrcccc}
\toprule
$p$ & $e$ & $m$ & $(-1)^m$ & $3^m$, $5^m$ & $2^m$ & $5^{m/2}$\\
\midrule
$61$ & $2$ & $30$ & $1$ & $1$, $1$ & $-1$ & $-1$\\
$67$ & $3$ & $22$ & $1$ & $1$, $1$ & $37$ & $-1$\\
$229$ & $2$ & $114$ & $1$ & $1$, $1$ & $-1$ & $-1$\\
$349$ & $2$ & $174$ & $1$ & $1$, $1$ & $-1$ & $-1$\\
$367$ & $3$ & $122$ & $1$ & $1$, $1$ & $283$ & $-1$\\
\bottomrule
\end{tabular}
\end{center}
Now let $p\equiv61\pmod{120}$. Then
$p\equiv1\pmod4$, $p\equiv5\pmod8$, $p\equiv1\pmod3$ and $p\equiv1\pmod5$, so $-1$, $3$ and $5$
are squares modulo $p$ and $2$ is not, and $H=(\F_p^\times)^2$ satisfies the hypotheses as soon
as $5$ is not a fourth power modulo $p$. For primes not dividing $30$, both conditions depend
only on the Frobenius class of $p$ in the Galois group of $\Q(\zeta_{120},5^{1/4})$ over $\Q$.
The prime $61$ satisfies them, so by the Chebotarev density theorem so does every prime in a
set of positive density.
\end{proof}

\section{Computations}\label{sec:comp}

\subsection{Checks of the identities}
The identity~\eqref{eq:reduction} for $\Lone$ and $\Ltwo$, the formula of
Lemma~\ref{lem:step1}, the two splittings in Section~\ref{sec:proof} and the three
identities of Section~\ref{sec:small} were compared with brute-force counts of solutions
over $\F_p^n$ for primes $p\le17$ and small $n$, on random functions and on random
colourings. They
agree to rounding error. Lemmas~\ref{lem:chain} and~\ref{lem:twoshift} were tested on
$3\cdot10^5$ random nonnegative sequences and on $3\cdot10^4$ random pairs of multiplications
on $\F_p^\times$, without a violation. These tests are not part of any proof.

\subsection{The local inequality}
The verification of Lemma~\ref{lem:local} described in its proof was run twice, once in
floating point and once in integer arithmetic, with the same $701\,500$ boxes. As a control,
replacing the constant $\tfrac1{200}$ by $\tfrac{3}{250}$ makes the procedure stop at an
explicit point where the inequality fails. The coefficients of $\ell$ were found by linear
programming: one maximises the constant subject to the three linear conditions that make
$\sum_r\ell_r$ equal to $\sum x_r^2+\sum x_rx_{3r}$ and to the inequality at sampled points,
adding violated points until none is found. For the five frequencies
$r,2r,3r,4r,6r$ the optimum of this program is about $0.0102$ in place of $\tfrac1{200}$;
with the four frequencies $r,2r,3r,4r$ alone it is negative.

\subsection{The constant in Theorem~\ref{thm:gap}}
We minimised $\Phi_{\Lone}(a)/\sum_\rho|a_\rho|^4$ numerically over templates supported on the
numbers $2^i3^j$ with $(i,j)$ in boxes up to $16\times10$, and over functions on $\Z$ and on
$\Z/m$, $m\le21$, on which multiplication by $2$ and by $3$ act as translations. The smallest
value found is $0.15685\ldots$. It is attained when $3$ and $4$ act by the same translation,
by a real function concentrated on about six consecutive sites, and the values on boxes
decrease towards it. For $\Ltwo$ the same searches give the minimum $0$ and no negative
value, in agreement with Theorem~\ref{thm:main} and Proposition~\ref{prop:nogap}. For the
systems with second row $(3,-3,1,0,-1)$, $(4,-4,1,0,-1)$, $(5,-5,1,0,-1)$ and $(1,-1,4,0,-4)$,
which are uncommon by \cite[Theorem~1.10]{DLZ}, they find negative values.

\subsection{Equality for $\Ltwo$}
For each prime $7\le p\le139$ we minimised $\Phi_{\Ltwo}(a)/\sum_r|a(r)|^4$ over
$a\colon\F_p^\times\to\C$ with $a(-r)=\ol{a(r)}$, by local optimisation from $25$ random starts.
The minimum is below $10^{-7}$ for $p=61$ and $p=67$, and above $0.005$ for every other prime
in this range. For $p=61$ and $p=67$ the minimisers have constant modulus on a coset of the
subgroup of squares, respectively cubes, which led to Proposition~\ref{prop:equal}. The
functions of Proposition~\ref{prop:equal} were checked by counting all $p^3$ solutions for
$p=61,67$. The numerical minimisation is not a proof that no equality occurs for the other
primes.

The scripts \texttt{verify\_common\_2x5.py} and \texttt{verify\_equality\_L2.py}, which can be
found at \url{https://github.com/vihaanvajpeyi/on-common-systems}, carry out the checks of this
section, including the exact verification of Lemma~\ref{lem:local}. The numerical minimisations
are not part of any proof.

\section{Limits of the method and open problems}

The proof of Theorem~\ref{thm:main} discards the square $|u_1+u_2+u_3|^2$. For $\Ltwo$
nothing is lost in the limit, by Proposition~\ref{prop:nogap}. For $\Lone$ the form $R_1$ left
after discarding the square is not bounded below by a positive multiple of $\sum x_r^2$: if
$x_\rho=1$ for $\rho=\pm3^{N-1-n}4^n$ and $\rho=\pm2\cdot3^{N-1-n}4^n$, $0\le n<N$, and
$x_\rho=0$ otherwise, then the form, read for templates, equals $3$ while
$\sum x_\rho^2=4N$. So the gap of
Theorem~\ref{thm:gap} comes entirely from the square.

\begin{question}
What is the largest constant $\kappa$ such that
$t_{\Lone}(f)+t_{\Lone}(1-f)\ge\tfrac1{16}+\kappa\|f-\E f\|_{U^2}^4$ for all $f$ and all
$p\ge5$? Is it the minimum of the one-dimensional problem of Section~\ref{sec:comp},
$\kappa=0.15685\ldots$?
\end{question}

\begin{question}
Is the condition of Proposition~\ref{prop:equal} also necessary? That is, if
$t_{\Ltwo}(f)+t_{\Ltwo}(1-f)=\tfrac1{16}$ for some non-constant $f\colon\F_p^n\to[0,1]$, must
$\F_p^\times$ have a subgroup $H$ with $-1,3\in H$, $5\in H\setminus H^2$ and $2\notin H$?
\end{question}

Kam\v{c}ev, Liebenau and Morrison conjectured that no $2\times5$ system of girth $4$ is
Sidorenko \cite[Conjecture~5.1]{KLM2}. For a system of girth $4$ and $f=\alpha+h$ with
$\E h=0$ one has $t_L(f)=\alpha^5+\alpha\Phi_L(h)+t_L(h)$, so a system with $\Phi_L(h)<0$ for
some $h$ is not Sidorenko. For $\Lone$ and $\Ltwo$ this local test fails by
Theorem~\ref{thm:main}, and the conjecture is open for them. A numerical search over
functions $f\colon\F_p^n\to[0,1]$ with $p^n\le49$ found no $f$ with $t_L(f)<(\E f)^5$ for
either system; the near-minimisers have small density, where the difference tends to $0$.

\begin{question}
Are $\Lone$ and $\Ltwo$ Sidorenko over $\F_p$ for large $p$?
\end{question}

Lemma~\ref{lem:chain} is a statement about a quadratic form that is nonnegative on the
positive orthant without being a sum of squares plus a form with nonnegative coefficients
(Remark~\ref{rem:spn}). It would be useful to know other forms of this kind that arise from
linear systems.

\end{document}